\documentclass[a4paper, oneside, 11pt]{article}

\usepackage[utf8]{inputenc}
\usepackage[T1]{fontenc}
\usepackage[english]{babel}
\usepackage[margin=3cm]{geometry}
\usepackage{amsmath,amssymb,amsfonts,amsthm,latexsym}
\usepackage{enumerate,enumitem}
\usepackage{graphics,graphicx}
\usepackage{hyperref}
\usepackage[capitalize]{cleveref}

\numberwithin{equation}{section}

\theoremstyle{plain}
\newtheorem{theorem}{Theorem}[section]
\newtheorem{proposition}[theorem]{Proposition}
\newtheorem{lemma}[theorem]{Lemma}
\newtheorem{corollary}[theorem]{Corollary}

\theoremstyle{definition}
\newtheorem{definition}[theorem]{Definition}

\theoremstyle{remark}
\newtheorem{remark}[theorem]{Remark}
\newtheorem{example}[theorem]{Example}

\let\epsilon=\varepsilon
\let\phi=\varphi
\let\theta=\vartheta

\title{Pre-Riesz spaces as lattice-normed spaces and order compact operators}
\author{Youssef Azouzi, Mohamed Amine Ben Amor,  Onno van Gaans, Anke Kalauch}
\begin{document}
\maketitle

\begin{abstract}
We investigate order compact sets and order compact operators in ordered vector spaces, with a particular focus on  pre-Riesz spaces. 
Every Archimedean pre-Riesz space can be viewed as a lattice-normed space, where the vector norm is defined via the modulus in its Riesz completion. In this setting, we study the relation between compact operators in the sense of lattice-normed spaces and order compact operators. 
We also provide conditions under which the relatively uniform limit of a sequence of compact dominated operators between lattice-normed spaces
is again compact.
\end{abstract}

\section{Introduction}

In the theory of Banach lattices, there are various notions of compactness of operators involving order structure (order intervals, disjoint sequences, etc.), see, e.g., \cite[Chapter 3]{Mey1991}, \cite[Chapter 5]{AliBur1985} and references therein.
Several of these are captured in the setting of compact operators between lattice-normed spaces, see
 \cite{AydEmeOezMar2018}, where compact operators are defined by means of order convergence. Properties of such operators are also given in \cite{AzoBenA2023}. More Turkish delights are served in  \cite{EOGezOU2021} in the setting of  Riesz spaces.  
 
 For ordered vector spaces $X$ and $Y$, a set $M\subseteq X$ is \emph{order compact} whenever every net in $M$ has a subnet which order converges in $M$. In the same spirit, a linear operator $T\colon X\to Y$ is called \emph{order compact} if, for every order bounded net $(x_\alpha)_{\alpha\in A}$ in $X$,
 the net $(T(x_\alpha))_{\alpha\in A}$ has an order convergent subnet.  
 We study this for the usual three types of order convergence. 

The purpose of the present work is twofold: First, we establish basic properties of order compact sets and order compact operators, with particular emphasis on pre-Riesz spaces.
 Second, we use the fact that every Archimedean pre-Riesz space can naturally be regarded as a lattice-normed space, where the vector norm is defined via the modulus in a vector lattice cover. 
 This allows us to compare order-compact operators with compact operators in the sense of lattice-normed spaces.

In Section 2, we collect preliminaries on pre-Riesz spaces and the three different types of order convergence. 
Section 3 is dedicated to order compact sets and their properties. In particular, we clarify that the definition does not depend on the choice of order convergence. 
We relate order compact, order closed, and order bounded sets.
The issue of order compact sets versus norm compact sets is illustrated in some examples.

In Section 4, order compact operators are studied, 
 and it is shown  that the three different types of order convergence lead to the same order compact operators. We investigate basic properties of order compact operators and their relation to order bounded and order continuous operators, also regarding compositions. In examples, the relation to norm compact operators is studied.
 
 It is observed in Section 5 that  pre-Riesz spaces are lattice-normed spaces. We provide conditions under which boundedness, continuity, and compactness of operators (in the sense of lattice-normed spaces) coincide with order boundedness, order continuity, and order compactness, respectively.
 
 Finally, in Section 6, we give an instance where the relatively uniform limit of compact operators between lattice-normed spaces is compact.

\section{Pre-Riesz spaces and order convergence}


For the usual notions in Riesz spaces (vector lattices), see, e.g., \cite{AliBur1985,AliBor1999}.
Pre-Riesz spaces were introduced and studied in \cite{Haa1993}, for an extended investigation see  \cite{KalGaa2019}. An ordered vector space $(X,K)$ is called a \emph{pre-Riesz space} if there is a pair $(E,i)$, where $E$ is a vector lattice and $i \colon X \to E$ is a bipositive linear map such that $i[X]$ is order dense in $E$. The latter  means that, for every $y \in E$, one has
\[
y = \inf\left\{ i(x); \ x\in X,\, i(x) \geq y \right\}.
\]
Note that bipositivity implies injectivity.
Such a pair $(E,i)$ is called a \emph{vector lattice cover} of $X$.  The smallest vector lattice cover is unique up to order isomorphism and is called the \emph{Riesz completion}.
Note that every pre-Riesz space is directed, and every Archimedean directed ordered vector space is pre-Riesz, see, e.g., \cite[Proposition 2.2.3]{KalGaa2019}.

A pre-Riesz space $(X,K)$ is called \emph{pervasive in a vector lattice cover $(E,i)$} if, for every $v\in E_+\setminus\{0\}$, there is $x\in K\setminus \{0\}$ with $i(x)\leq v$.  If $X$ is pervasive in one vector lattice cover, then it is pervasive in every one, see \cite[Proposition 2.8.8]{KalGaa2019}, and we simply say that $X$ is \emph{pervasive}. 

In \cite{HauKal2021}, three different types of order convergence in an ordered vector space $(X,K)$ are studied. We use the characterization in \cite[Proposition 5.6]{HauKal2021} for the subsequent definitions. Recall that, for a net $(v_\alpha)_{\alpha\in A}$ in $X$, the notion $v_\alpha\downarrow 0$ means that this net is decreasing and the infimum of the set $\{v_\alpha;\, \alpha\in A\}$ exists and is zero.

\begin{definition}\label{def:o-conv}
	Let $(x_\alpha)_{\alpha\in A}$ be a net in $X$ and $x\in X$. We define 
	\begin{itemize}
		\item[(i)] $x_\alpha\xrightarrow{o_1}x$ if there is a net $(v_\alpha)_{\alpha\in A}$ in $X$ with $v_\alpha\downarrow 0$  such that, for every $\alpha\in A$, one has $\pm(x_\alpha-x)\leq v_\alpha$.
		\item[(ii)] $x_\alpha\xrightarrow{o_2}x$ if there is a net $(v_\alpha)_{\alpha\in A}$ in $X$ with $v_\alpha\downarrow 0$ and $\alpha_0\in A$ such that, for every $\alpha\in A$, $\alpha\geq \alpha_0$, one has $\pm(x_\alpha-x)\leq v_\alpha$.
		\item[(iii)] $x_\alpha\xrightarrow{o_3}x$ if there is a net $(v_\beta)_{\beta\in B}$ in $X$ with $v_\beta\downarrow 0$ and
		a map $\eta\colon B\to A$ such that, for every $\beta\in B$ and $\alpha\geq \eta(\beta)$, one has $\pm(x_\alpha-x)\leq v_\beta$.
	\end{itemize}	
\end{definition}
Clearly, $o_1$-convergence implies $o_2$-convergence, and $o_2$-convergence implies $o_3$-conver\-gence. The converse implications are not true, in general, for a discussion of examples see \cite[Remark 3.11]{HauKal2021}. The following observation is well-known.

\begin{lemma} \label{lem:oconvobdd}
	Let $X$ be directed.
	If the net $(x_\alpha)_{\alpha\in A}$ $o_3$-converges in $X$ then there exist $\alpha_0\in A$ and $v\in X$ such that, for every $\alpha\in A_{\geq \alpha_0}$, we have $\pm x_\alpha\leq v$.
\end{lemma}

\begin{proof}
	If the net $(x_\alpha)_{\alpha\in A}$ $o_3$-converges in $X$, then there is $x\in X$, a net $(v_\beta)_{\beta\in B}$ in $X$ with $v_\beta\downarrow 0$, and
	a map $\eta\colon B\to A$ such that, for every $\beta\in B$ and $\alpha\geq \eta(\beta)$, one has $\pm(x_\alpha-x)\leq v_\beta$. Fix $\beta_0\in B$ and let $\alpha_0:=\eta(\beta_0)$.
	As $X$ is directed, there is $w\in X$ with $w\ge \pm x$. Let $v:=v_{\beta_0}+w$. Then, for every $\alpha\geq \alpha_0$, $\pm x_\alpha\leq v$. 
\end{proof}

For a given net  $x:=(x_\alpha)_{\alpha\in A}$ in $X$, a net $s:=(s_\beta)_{\beta\in B}$ is called a \emph{subnet} of $x$ if  there exists an increasing cofinal map $\varphi\colon B\to A$ such that, for every $\beta\in B$, one has $s_{\beta}=x_{\varphi(\beta)}$.  Hereby, $\varphi$ is said to be \emph{cofinal} if, for every $\alpha\in A$, there is $\beta\in B$ such that $\alpha\leq \varphi(\beta)$. Clearly, if $s$ is a subnet of $x$ and $t$ is a subnet of $s$, then $t$ is a subnet of $x$.

Later on, norms on ordered vector spaces play a role.
Let $(V,V_+,\left\|\cdot\right\|)$ be an ordered normed space. The norm is called 
\emph{semimonotone} if there is $C\in \mathbb{R}_+$ such that, for every $x,y\in V$ with $0\leq x\leq y$, one has $\|x\|\leq C\|y\|$. The norm is called
\emph{order continuous} if, for every net  $(v_\alpha)_{\alpha\in A}$ in $V$ that decreases to $0$, one has  $\inf\left\{\|v_\alpha\|;\ \alpha\in A\right\}=0$.
We will also need \emph{order unit spaces} $(V,V_+,\left\|\cdot\right\|_u)$. Hereby, $V$ is Archimedean, $u$ is an order unit in $V$ and, for $x\in V$, 
\[\|x\|_u:=\inf\left\{\lambda\in \mathbb{R};\ x\in [-\lambda u,\lambda u]\right\}\] 
defines a norm on $V$. Note that, in order unit spaces, the norm convergence implies relatively uniform convergence, which implies $o_1$-convergence, and, hence, $o_2$- and $o_3$-convergence.
In the next lemma, we summarize results in finite dimensions.

\begin{lemma} \label{lem:findim} Let $X$ be a finite-dimensional Archimedean directed ordered vector space, endowed with a norm.
	Let  $k\in\{1,2,3\}$.
	\begin{itemize} 
		\item[(i)] A net in $X$ $o_k$-converges to $x$ if and only if it norm converges to $x$.
		\item[(ii)] Every order bounded net in $X$ has an $o_1$-convergent subnet.
		\item[(iii)]  A net in $(\mathbb{R}^n,\mathbb{R}^n_+)$ $o_k$-converges if and only if it converges coordinate-wise in $\mathbb{R}$.
	\end{itemize}
\end{lemma}
\begin{proof}
	By \cite[Corollary 1.5.14]{KalGaa2019}, the cone $K$ is closed, and by \cite[Proposition 1.5.13]{KalGaa2019}, the interior of $K$ is non-empty. Due to \cite[Proposition 1.5.11]{KalGaa2019}, the elements of the interior of $K$ are precisely the order units. Fix an order unit $u$ and note that the corresponding order unit norm $\left\|\cdot\right\|_u$ is equivalent to the norm in $X$.   \cite[Proposition 1.5.16]{KalGaa2019} yields
	that the norm is semimonotone with constant $M$. 
	
	(i) Let $(x_\alpha)_{\alpha\in A}$ be a net in $X$ and let $x\in X$. Assume that $(x_\alpha)$ norm converges to $x$. Then the convergence is also with respect to $\left\|\cdot\right\|_u$, i.e., convergence with respect to the regulator $u$, which implies $o_1$-convergence.
	
	Conversely, assume that $(x_\alpha)$ $o_3$-converges to $x$, i.e., there is a net $(v_\beta)_{\beta\in B}$ in $X$ with $v_\beta\downarrow 0$ and
	a map $\eta\colon B\to A$ such that, for every $\beta\in B$ and $\alpha\geq \eta(\beta)$, one has $\pm(x_\alpha-x)\leq v_\beta$.
		In the proof of \cite[Proposition 4]{KalSteGaa2021}, it is shown that $(v_\beta)$ norm converges to $0$.
	Let $\varepsilon>0$ and let $\beta_0$ be such that, for every $\beta\in B_{\geq \beta_0}$, we have that $\|v_\beta\|\leq \varepsilon$. For every $\alpha\in A_{\geq \eta(\beta_0)}$, the semimonotonicity of the norm yields $\|x_\alpha-x\|\leq M\|v_\beta\|< M \varepsilon$. Hence, $(x_\alpha)$ converges in norm to $x$.
	
		(ii) is a consequence of \cite[Lemma 1.5.22]{KalGaa2019}, whereas the assertion in (iii) is a direct consequence of (i).
\end{proof}

\begin{remark}\label{rem:Riesz_compl_o_compact}
	If $X$ is a pre-Riesz space and $(E,i)$ a vector lattice cover of $X$, then the $o_k$-convergence of a net $(x_\alpha)$ in $X$ implies the $o_k$-convergence of the net $(i(x_\alpha))$ in $E$, see, e.g., \cite[Proposition  1.6.2]{KalGaa2019}. For $o_1$-convergence, in \cite[Example 3.7.10]{KalGaa2019} it is shown that the converse is not true, in general. Example \ref{exa:counterexaoconv} below will show that, in general, the converse is not true for $o_2$- and $o_3$-convergence, respectively.
\end{remark}

We need the following dominated convergence theorem for nets, which is given in \cite[Theorem 11]{AzoNas2023}.
\begin{theorem}\label{Azouzi}
Let $E$ be a Dedekind complete Riesz space. Consider the space $E^{\mathbb{N}}$ of all sequences in $E$. Let $x\in E^{\mathbb{N}}$ and let $(x_\alpha)_{\alpha\in A}$ be a net in $E^{\mathbb{N}}$. Assume that, for every $n\in\mathbb{N}$, the net $(x_\alpha(n))_{\alpha\in A}$ $o_1$-converges to $x(n)$ in $E$, and there exists $y\in E^{\mathbb{N}}$	such that the sequence $$\left(\sum_{n=1}^N y(n)\right)_{N\in\mathbb{N}}$$  $o_1$-converges in the universal completion $E^u$ of $E$ and, for every $n\in \mathbb{N}$ and $\alpha\in A$, $|x_\alpha(n)|\leq y(n)$.
Then, for every $\alpha\in A$, the sequences $$\left(\sum_{n=1}^N x(n)\right)_{N\in\mathbb{N}}\
\mbox{ and }\ \left(\sum_{n=1}^N x_\alpha(n)\right)_{N\in\mathbb{N}}
 $$ 
$o_1$-converge in $E$, where we denote the limits by $z$ and $z_\alpha$, respectively. Moreover, the net $(z_\alpha)_{\alpha\in A}$ $o_1$-converges in $E$ to $z$.
\end{theorem}

\begin{example}
	\label{exa:counterexaoconv} We intend to modify \cite[Example 3.7.10]{KalGaa2019}.
	We apply Theorem \ref{Azouzi} for $E=\mathbb{R}$. Note that $E^u=\mathbb{R}$ and that $o_1$-convergence in $\mathbb{R}$ is the usual convergence. 	
	Consider the vector lattice
	\[Y=\{y=(y_i)_{i\in\mathbb{Z}}\in \ell^{\infty}(\mathbb{Z});\ \lim_{i\rightarrow
		\infty} y_i 
	\mbox{ exists}\}\]
	and its subspace 
	$$Z=\{x= (x_i)_{i\in\mathbb{Z}}\in Y;\
	\sum_{k=1}^{\infty}\frac{x_{-k}}{2^k}=\lim_{i\rightarrow \infty} x_i\}\,.$$ 
	It is shown in \cite[Example 3.7.10]{KalGaa2019} that $Z$ is order dense in $Y$, hence $(Y,I)$ is a vector lattice cover of $Z$ where $I\colon Z\to Y$, $z\mapsto z$.
	As $Z$ is not a Riesz space and has co-dimension $1$ in $Y$,  $(Y,I)$ is even the Riesz completion of $Z$.

	As usual, for $i\in \mathbb{Z}$, denote $e^{(i)}=\left(e^{(i)}_j\right)_{j\in \mathbb{Z}}$ with $e^{(i)}_j=1$
	if $i=j$ and  $e^{(i)}_j=0$ otherwise.
	It is shown that the sequence $\left(e^{(m)}\right)_{m\in\mathbb{N}}$ in $Z$ $o_1$-converges
	to $0$ in $Y$, and that it does not $o_1$-converge in $Z$.
	We intend to show that it does not even $o_3$-converge in $Z$, where we use nets rather than sequences.
	We argue by  contradiction.  Suppose that there is $v\in Z$ such
	that  $e^{(m)} \xrightarrow{o_3} v$ in $Z$. Then 
	$e^{(m)} \xrightarrow{o_3} v$ in $Y$, hence $v=0$. 
	Consequently, there is a
	net  $\left(v^{(\beta)}\right)_{\beta\in B}$ in $Z$ with  $v^{(\beta)}\downarrow_\beta
	0$ and 
	$\eta\colon B\to \mathbb{N}$ such that, for every $\beta\in B$ and $m\geq \eta(\beta)$, we have 
		$e^{(m)}\le v^{(\beta)}$. 
		Fix $\beta\in B$. For every $m\geq \eta(\beta)$, we get
		$1=e^{(m)}_m\leq v^{(\beta)}_m$, hence 
		$\lim_{m\to \infty}v^{(\beta)}_m\geq 1$. Since $v^{(\beta)}\in Z$, we obtain
		  $\sum_{k=1}^{\infty}\frac{v^{(\beta)}_{-k}}{2^k}\ge 1$.
		  Fix $\beta_0\in B$ and consider the net $\left(v^{(\beta)}\right)_{\beta\in B_{\geq \beta_0}}$, which is dominated by $v^{\beta_0}$. 
		  If  
		  $v^{(\beta)}_{-k}\downarrow_\beta 0$ for every $k\in\mathbb{N}$, then Theorem \ref{Azouzi} would imply that  $\sum_{k=1}^{\infty}\frac{v^{(\beta)}_{-k}}{2^k}\downarrow_\beta 0$, which is not true.
		   Hence, there
	are $k\in\mathbb{N}$ and $\delta \in(0,1)$ such that $v^{(\beta)}_{-k}\ge
	\delta$ for every $\beta\in B_{\geq \beta_0}$. Put $w=\delta e^{(-k)}- 2 \delta
	e^{(-k-1)}$, then $w\in Z$ and $w\le\delta e^{(-k)}\le v^{(\beta)}$ for every 
	$\beta\in B_{\geq \beta_0}$. 
	As $v^{(\beta)}\downarrow_\beta 0$ in $Z$, it follows that $w\leq 0$, which is a contradiction. Consequently, the sequence 
	$\left(e^{(m)}\right)_{m\in\mathbb{N}}$  does not $o_3$-converge in $Z$.
	Summing up, $o_k$-convergence in $Y$ does not imply $o_k$-convergence in $Z$, for $k\in\{1,2,3\}$.
\end{example}	
	
Observe that in Example \ref{exa:counterexaoconv} the space $Z$ is not pervasive, see  \cite[footnote on p. 242]{KalGaa2019}.
The subsequent statement is shown in \cite[Proposition 3.7.12]{KalGaa2019}.

\begin{proposition}\label{pro:pervasive_o3}
	Let $X$ be a pervasive Archimedean pre-Riesz space and let $(E,i)$ be a vector lattice cover of $X$. For a net $(x_\alpha)_{\alpha\in A}$ in $X$ and $x\in X$, we have $x_\alpha\xrightarrow{o_3}x$ if and only if $i(x_\alpha)\xrightarrow{o_3}i(x)$.
\end{proposition}


For ordered vector spaces $X$, $Y$ and $k,l\in\{1,2,3\}$, a linear map $T\colon X\to Y$ is called \emph{$o_k$-$o_l$-continuous} if, for every net  $(x_\alpha)_{\alpha\in A}$ in $X$ that $o_k$-converges to $x\in X$, we have that $(T(x_\alpha))_{\alpha\in A}$ $o_l$-converges to $Tx$. 

\begin{remark}\label{rem:oo}
	For $k,i,j\in\{1,2,3\}$ with $i< j$, $o_k$-$o_i$-continuity implies $o_k$-$o_j$-continuity, and $o_j$-$o_k$-continuity implies $o_i$-$o_k$-continuity. Hence, the weakest one of these types of continuity is $o_1$-$o_3$-continuity.
\end{remark}

The following result is given in \cite[Proposition 9.1]{HauKal2021}.
\begin{proposition} Let $X$ be Archimedean and $k\in\{1,2,3\}$. If the map $T\colon X\to Y$ is $o_k$-$o_k$-continuous, then $T$ is order bounded.	
\end{proposition}


\begin{remark} \label{rem:oopositive}
	If $T\colon X\to Y$ is a positive operator and $k\in\{1,2,3\}$, then, by \cite[Proposition 7.1]{HauKal2021}, $o_k$-$o_k$-continuity can be characterized by decreasing nets as follows: For every net $(x_\alpha)$ in $X$ with $x_\alpha\downarrow 0$, it holds $T(x_\alpha)\downarrow 0$.
	In particular, all types of $o_k$-$o_k$-continuity coincide.
	In this case, we use the terminology \emph{order continuous}. 
\end{remark}

\begin{remark} \label{rem:emb_o_cont}
	If $X$ is a pre-Riesz space and $(E,i)$ a vector lattice cover of $X$, then the embedding map $i\colon X\to E$ is order continuous, see \cite[Propositions 2.3.20 and 2.3.27]{KalGaa2019}.
\end{remark}

\section{Order compact sets}

Throughout the section, let $X$ be an ordered vector space. 

\begin{definition}\label{def:o_compact}
 A set $M\subseteq X$ is called \emph{order compact} if every  net in $M$ has an $o_3$-convergent subnet with limit in $M$.
 \end{definition}
In this section, we will show that it does not matter in Definition \ref{def:o_compact} which of the three types of order convergence we choose. For this purpose, we investigate convergent subnets.

\begin{remark}\label{rem:o_i_conv}
		If $x:=(x_\alpha)_{\alpha\in A}$ is an $o_2$-convergent net in $X$ with the corresponding $\alpha_0\in A$, see Definition \ref{def:o-conv}, then the net $(x_\alpha)_{\alpha\in A_{\geq \alpha_0}}$ is an $o_1$-convergent subnet of $x$, where $A_{\geq \alpha_0}:=\{\alpha\in A;\, \alpha\geq \alpha_0\}$, see also \cite[Remark 3.8]{HauKal2021}. Indeed, the map $\varphi\colon A_{\geq \alpha_0}\to A$, $\alpha\mapsto \alpha$, is increasing and cofinal, as, since $A$ is directed, for every $\alpha\in A$, there is a $\beta \in A_{\geq \alpha_0}$ with $\varphi(\beta)=\beta \geq \alpha$.
\end{remark}
A version of the subsequent theorem has been given for vector lattices in \cite{AbeCheWeb2023}.
\begin{theorem}\label{the:subnet}
	Let  $(x_\alpha)_{\alpha\in A}$ be a net in $X$, and let $x\in X$. If $(x_\alpha)$ $o_3$-converges to $x$, then there is a subnet $(s_\gamma)_{\gamma\in \Gamma}$ of $(x_\alpha)$ that $o_2$-converges to $x$.
\end{theorem}

\begin{proof}
	Let $(x_\alpha)$ $o_3$-converge to $x$, i.e.,
there exists a net $(v_{\beta})_{\beta\in B}$ in $X$ with $v_\beta\downarrow 0$ and a map $\eta\colon B\to A$ such that, for every $\beta\in B$ and $\alpha \in A_{\geq \eta(\beta)}$, one has $\pm (x_\alpha-x)\leq v_\beta$. For $(\alpha,\beta)\in A\times B$, define $M_{(\alpha,\beta)}:=\left\{\delta\in A;\ \delta\geq \alpha,\ \delta\geq \eta(\beta)\right\}$, which is non-empty. By the axiom of choice, there exists a function $\delta\colon A\times B\to A$ with $\delta(\alpha,\beta)\in M_{(\alpha,\beta)}$, for every $(\alpha,\beta)\in A\times B$. Define $\Gamma:=A\times B$ with entry-wise order and, for $(\alpha,\beta)\in\Gamma$,  $s_{(\alpha,\beta)}:=x_{\delta(\alpha,\beta)}$ and $w_{(\alpha,\beta)}:=v_\beta$.
Then, for the nets $(s_\gamma)_{\gamma\in \Gamma}$ and $(w_\gamma)_{\gamma\in \Gamma}$, we obtain $w_{\gamma}\downarrow_\gamma 0$ and, for every $\gamma \in\Gamma$, $\pm\left(s_\gamma-x\right)\leq w_\gamma$. Thus, $(s_\gamma)$  $o_2$-converges to $x$. Furthermore, using the increasing cofinal map $\phi\colon \Gamma\to A$, $(\alpha,\beta)\mapsto \alpha$, we infer that $(s_\gamma)$ is a subnet of $(x_\alpha)$.
\end{proof}
\begin{example}
	\label{exa:fremlin}
	In \cite[Example 1.4]{AbrSir2005}, an example of Fremlin  is discussed which gives an $o_3$-convergent sequence that does not possess an $o_2$-convergent subsequence.
	Nevertheless, by Theorem  \ref{the:subnet},
	there is an $o_2$-convergent subnet.
	\end{example}

 The next statement ensures that it does not matter which type of order convergence is used in Definition \ref{def:o_compact}.
 
 \begin{proposition}
 	A set $M\subseteq X$ is  order compact if and only if every  net in $M$ has an $o_1$-convergent subnet with limit in $M$.
 \end{proposition}
 	\begin{proof} Let $M$ be order compact. Every net in $M$ has an $o_3$-convergent subnet, which has, by Theorem \ref{the:subnet},
 	 an $o_2$-convergent subnet. The latter  possesses an $o_1$-convergent subnet, by  Remark  \ref{rem:o_i_conv}.
 \end{proof}

As expected, order compact sets are closed for order convergence. 

\begin{proposition}
	Every order compact subset of $X$ is $o_3$-closed (and, hence, $o_1$-closed and $o_2$-closed). 
\end{proposition}

\begin{proof}
	Let $M\subseteq X$ be order compact. Let $\left(x_\alpha\right)_{\alpha\in A}$ be a net in $M$ which $o_3$-converges to $x\in X$. 
	As $M$ is order compact, there is a subnet $\left(y_\beta\right)_{\beta\in B}$ of $\left(x_\alpha\right)_{\alpha\in A}$ which $o_3$-converges to $y\in M$. 
	As the $o_3$-limit is unique (see, e.g., \cite[Remark 3.17]{HauKal2021}), we obtain $x=y\in M$.
	Hence, $M$ is $o_3$-closed.	
\end{proof}	

We relate order compact and order bounded sets, where the idea of the proof is taken from  \cite[Theorem 2]{AzoBenA2023}.
\begin{proposition}\label{pro:bono}
	Let $X$ be a directed ordered vector space. Then every order compact subset of $X$ is order bounded.
\end{proposition}

\begin{proof}
	Let $M\subseteq X$ be order compact. We show that $M$ is bounded above. Assume that this is not the case, then, for every $w\in X_+$, there is $x_w\in M$ such that $x_w\not\leq w$. As $X$ is directed, $\left(x_w\right)_{w\in X_+}$ is a net. As $M$ is order compact, there is a 
	subnet $\left(y_\gamma\right)_{\gamma\in \Gamma}$
	that $o_3$-converges to $y\in M$. Let $\varphi\colon \Gamma\to X_+$ be the according increasing cofinal map. By Lemma \ref{lem:oconvobdd}, there is $\gamma_0\in \Gamma$ and $v\in X_+$ such that, for every $\gamma\in \Gamma_{\geq \gamma_0}$, one has $y_\gamma\leq v$. 
	 As $X_+$ is directed, there is $v_1\in X_+$ such that $v_1\geq v$ and $v_1\geq \varphi(\gamma_0)$. As $\varphi$ is cofinal, there is $\gamma_1\in \Gamma$ such that, for every $\gamma\in\Gamma_{\geq \gamma_1}$, one has  $\varphi(\gamma)\geq v_1$. As $\Gamma$ is directed, there is $\gamma_2\in \Gamma$ with $\gamma_2\geq \gamma_0$ and $\gamma_2\geq \gamma_1$. Now, on the one hand,
	 \[x_{\varphi(\gamma_2)}=y_{\gamma_2}\leq v \leq v_1\leq \varphi(\gamma_2).\]
	 On the other hand, by construction of the net $\left(x_w\right)_{w\in X_+}$, one has 
	 \[x_{\varphi(\gamma_2)}\not\leq \varphi(\gamma_2),\]
	 which is a contradiction. We conclude that $M$ is bounded above. Similarly, one shows that $M$ is bounded below.
\end{proof}

 A set $M\subseteq X$ is called \emph{order pre-compact} if every net in $M$
 has an order Cauchy subnet. Hereby, a net $(x_\alpha)_{\alpha \in A}$ is called \emph{order Cauchy} if the double-indexed net $(x_\alpha-x_\beta)_{(\alpha,\beta) \in A\times A}$ $o_3$-converges to $0$.
 Note that we would get equivalent definitions of order pre-compact if in the definition of order Cauchy net we would use $o_2$- or $o_1$-convergence.
 In
\cite[Theorem 4.5]{AviBilTro2024}, the following is shown.

\begin{proposition} \label{pro:Sonntag} Let $E$ be an Archimedean atomic vector lattice. Then
 every order bounded
		 subset of $E$ is order pre-compact.
		\end{proposition}

 Convergence of order Cauchy nets relates to Dedekind completeness in the following way.
	The statement in (i) of the subsequent proposition is known, for a proof see, e.g., \cite[Proposition 9.10]{OBriTrovdW2023}.
\begin{proposition}\label{pro:sigma_Ded}
Let $E$ be an Archimedean vector lattice.
\begin{itemize}
	\item[(i)] $E$ is Dedekind complete if and only if every order Cauchy net is $o_3$-convergent.
	\item[(ii)] $E$ is $\sigma$-Dedekind complete if and only if every order Cauchy sequence is $o_3$-convergent.
\end{itemize}
 \end{proposition}
 \begin{proof}
  We show (ii), where the only if part is verbatim to (i). Assume that every order Cauchy sequence is $o_3$-convergent. Let $M\subset E$ be non-empty, countable, and bounded above. For every $n\in \mathbb{N}$, there is $x_n\in E$ such that $M=\{x_n;\ n\in\mathbb{N}\}$. Define $y_n:=\sup\left\{x_i;\ i\in\{1,\ldots,n\}\right\}$. In the Archimedean vector lattice $E$, the sequence $(y_n)_{n\in\mathbb{N}}$ is increasing and order bounded. By \cite[Lemma 9.9]{OBriTrovdW2023}, the sequence $(y_n)_{n\in\mathbb{N}}$ is order Cauchy, and hence,  $o_3$-convergent. Its limit $y$ is the supremum of $M$.
 \end{proof}
 
 From Propositions \ref{pro:Sonntag} and \ref{pro:sigma_Ded}, we get (i) in the following statement, which implies (ii) and (iii).
\begin{corollary} \label{cor:Dedatomic}
	Let $E$ be a Dedekind complete atomic vector lattice. Then
	\begin{itemize}
		\item[(i)] every order bounded net in $E$ has an $o_3$-convergent subnet, 
		\item[(ii)] every order bounded $o_3$-closed subset of $E$ is order compact, and
		\item[(iii)]  every order interval in $E$ is order compact.
	\end{itemize}
\end{corollary} 
In the special case of atomic KB-spaces, the statement in Corollary  \ref{cor:Dedatomic}(i) is observed in \cite[Remark 6]{AydEmeOezMar2018}.

\begin{example}\label{exa:lp}
	For $1\leq p \leq \infty$, the sequence space $E:=l^p(\mathbb{N})$ is a Dedekind complete atomic vector lattice, hence  the statements of Corollary \ref{cor:Dedatomic} are satisfied.
\end{example}

In ordered normed spaces, we address the issue of norm compact sets versus order compact sets.

\begin{proposition}\label{pro:normordercompact}
	Let $(V,V_+,\left\|\cdot\right\|_V)$ be an ordered normed space.
	\begin{itemize}
		\item[(i)] If the norm is semimonotone and order continuous, then every order compact set is norm compact.
		\item[(ii)] If $V$ is an order unit space, then every norm compact set is order compact.
	\end{itemize}
\end{proposition}

\begin{proof}
	(i) Let $M\subseteq V$ be an order compact set and let $\left(x_\alpha\right)_{\alpha\in A}$ be a net in $M$. Then there is a  subnet $\left(y_\beta\right)_{\beta\in B}$ of $\left(x_\alpha\right)_{\alpha\in A}$ that $o_3$-converges to $y\in M$. Thus, there exists a net $\left(v_\gamma\right)_{\gamma\in\Gamma}$ that decreases to $0$ with, for every $\gamma\in\Gamma$, there is $\beta_{\gamma}\in B$ such that, for every $\beta\in B_{\geq \beta_\gamma}$, one has 
	\[-v_\gamma\leq y_\beta-y\leq v_\gamma.\]
	As the norm is semimonotone, we obtain 
	\[
	\|y_\beta-y\|-\|v_\gamma\|\leq
 \|v_\gamma+y_\beta-y\|\leq 2C\|v_\gamma\|,
	\]
	hence $\|y_\beta-y\|\leq (2C+1)\|v_\gamma\|$, where the latter converges to $0$, as the norm is order continuous. Therefore, the subnet $\left(y_\beta\right)_{\beta\in B}$ is norm convergent in $M$. Thus, $M$ is norm compact.
	
	(ii) Let $M\subseteq V$ be a norm compact set and let $\left(x_\alpha\right)_{\alpha\in A}$ be a net in $M$. Then there is a  subnet 
	of $\left(x_\alpha\right)_{\alpha\in A}$ that norm converges in $M$, which implies that it $o_3$-converges in $M$. Hence, $M$ is order compact. 
\end{proof}

In \cite[Remark 7]{AydEmeOezMar2018} and \cite[Example 2.6]{EOGezOU2021}
it is stated that the sequence of Rademacher functions in $\mathrm{L}^1[0,1]$ is order bounded and
has no $o_3$-convergent subsequence. 
Here, we address the issue of subnets.

\begin{example} \label{exa:Rademacher}
	In \cite[Example 8]{AzoBenA2023} it is shown that the sequence of Rademacher functions in $\mathrm{L}^\infty([0,1])$ does not have an $o_3$-convergent subnet.
	In the same spirit, we consider $\mathrm{L}^p([0,1])$ for $1\leq p<\infty$.
	For every $n\in \mathbb{N}$ and $k\in \{1,\ldots, 2^n\}$, define
	\[\textstyle I_{n,k}:=\left[\frac{k-1}{2^n},\frac{k}{2^n}\right),\]
	its characteristic function $\bold{1}_{I_{n,k}}$
	and the Rademacher function 
	\[r_n:=\sum_{k=1}^{2^n}(-1)^{k-1}\bold{1}_{I_{n,k}}\]
	where the sequence $(r_n)_{n\in \mathbb{N}}$ is order bounded in $\mathrm{L}^p([0,1])$. We show that it does not have an $o_3$-convergent subnet. Indeed, assume that $(x_\alpha)_{\alpha\in A}$ is an $o_3$-convergent subnet of $(r_n)$. Then there exists a net $(u_\beta)_{\beta\in B}$ in $\mathrm{L}^p([0,1])$ that decreases to $0$ and $x\in \mathrm{L}^p([0,1])$ such that, for every $\beta\in B$, there is $\alpha_\beta\in A$ such that, for every $\alpha\in A$ with $\alpha\geq \alpha_\beta$, one has $|x_\alpha-x|\leq u_\beta$. As the norm in $\mathrm{L}^p([0,1])$ is order continuous, see \cite[Theorem 12.7]{AliBor1999}, we have $\|u_\beta\|_p\downarrow 0$, and, hence, $\|x_\alpha-x\|_p\rightarrow 0$, thus $(x_\alpha)$ is a Cauchy net. On the other hand, for $m<n$, one calculates $\|r_m-r_n\|_p=2^{1-\frac{1}{p}}$, a contradiction.		
	We conclude that the order interval $[-\bold{1},\bold{1}]$ in $\mathrm{L}^p([0,1])$ is not order compact.
	\end{example}

Next we give instances where 
order compactness and norm compactness differ, cf. Proposition \ref{pro:normordercompact}.
\begin{example}
	Consider the space $l^\infty(\mathbb{N})$ and its closed unit ball $B$, which is an order interval. By Corollary \ref{cor:Dedatomic}, $B$ is order compact. Clearly, $B$ is not norm compact.
	\end{example}

\begin{example} We give a set that is
	norm compact, but not order compact. Consider in $\mathrm{L}^1[0,1]$, for $n\in \mathbb{N}_{\geq 1}$, the element 
	\[x_n:=n\bold{1}_{\left[\frac{1}{n+1}, \frac{1}{n}\right)}\] and the set 
	$M= \{x_n;\ n\in \mathbb{N}_{\geq 1}\}\cup \{0\}$. Then $\|x_n\|=\frac{1}{n+1}\downarrow 0$, hence $M$ is norm compact. Further, for $n\neq m$, one has $x_n\perp x_m$. Therefore, if $u\in \mathrm{L}^1[0,1]$ would be an upper bound of $M$, then, for every $N\in \mathbb{N}_{\geq 1}$, one has $u\geq \sum_{n=1}^N x_n$, which contradicts the fact that $u$ has a finite integral. Hence, $M$ is not order bounded and, by Proposition \ref{pro:bono}, not order compact.
\end{example}

\section{Order compact operators}

In this section, let $X$, $Y$, and $Z$ be ordered vector spaces.

\begin{definition}
	An operator $T\colon X\to Y$ is called \emph{order compact} if, for every order bounded net $(x_\alpha)_{\alpha\in A}$ in $X$,
	the net $(T(x_\alpha))_{\alpha\in A}$ has an $o_3$-convergent subnet. 
\end{definition}

\begin{proposition} \label{pro:oocompact}
	Let $k\in\{1,2\}$. The operator 
	$T\colon X\to Y$ is order compact if and only if, 
	for every order bounded net $(x_\alpha)_{\alpha\in A}$ in $X$,
	the net $(T(x_\alpha))_{\alpha\in A}$ has an $o_k$-convergent subnet. 
\end{proposition}

\begin{proof}
	Clearly, if for every order bounded net $(x_\alpha)_{\alpha\in A}$ in $X$
	the net
	$(T(x_\alpha))_{\alpha\in A}$ has an $o_1$-convergent subnet, then this subnet is $o_2$-convergent, and $o_3$-convergent, hence $T$ is order compact.
	
	Conversely, if $T$ is order compact, then, by Theorem \ref{the:subnet},
	for every order bounded net $(x_\alpha)_{\alpha\in A}$ in $X$,
	the net
	$(T(x_\alpha))_{\alpha\in A}$ has an $o_2$-convergent subnet, which possesses an $o_1$-convergent subnet, by  Remark  \ref{rem:o_i_conv}.
\end{proof}

Identity operators on infinite-dimensional spaces may or may not be order compact. 

\begin{example}\label{exa:IdOp}
By Example \ref{exa:Rademacher}, for $1\leq p\leq \infty$, the sequence of Rademacher functions in $\mathrm{L}^p[0,1]$ is order bounded, but does not have an $o_3$-convergent subnet. Hence, the identity operator $I\colon \mathrm{L}^p[0,1]\to \mathrm{L}^p[0,1]$ is not order compact. By Example \ref{exa:lp}, for $1\leq p\leq \infty$, the identity operator $I\colon l^p(\mathbb{N})\to l^p(\mathbb{N})$ is order compact.
\end{example}


Next, we consider compositions of operators.
By Remark \ref{rem:oo}, in  the subsequent lemma it suffices to consider the weakest continuity in (i).

\begin{proposition}\label{lem:composition_1}
\begin{itemize}
	\item[(i)] If $T\colon X\to Y$ is order compact and $S\colon Y\to Z$ is $o_1$-$o_3$-continuous, then $S\circ T\colon X\to Z$ is order compact.
	\item[(ii)] If $S\colon X\to Y$ is order bounded and $T\colon Y\to Z$ is order compact, then $T\circ S\colon X\to Z$ is order compact.
	\end{itemize}
		
\end{proposition}
\begin{proof}
	To show (i), let $(x_\alpha)_{\alpha\in A}$ be an order bounded net in $X$. By Proposition \ref{pro:oocompact}, there exists a directed set $B$ and an increasing cofinal map $\varphi\colon B\to A$ such that $(T(x_{\varphi(\beta)}))_{\beta \in B}$ is $o_1$-convergent. Hence, $((S\circ T)(x_{\varphi(\beta)}))_{\beta \in B}$ is $o_3$-convergent. The statement in 	
	(ii) is straightforward.
\end{proof}

Now we relate the order compactness of sets and operators.

\begin{proposition}Let $T\colon X\to Y$ be a linear operator.
	\begin{itemize} 
		\item[(i)] If $T$ is order compact, then, for every order bounded set $M\subseteq X$, one has that $T[M]$ is order pre-compact in $Y$.
		\item[(ii)] Let, in addition, $Y$ be Dedekind complete. Let $T$ be such that, for every order bounded set $M\subseteq X$,  $T[M]$ is order pre-compact in $Y$. Then $T$ is order compact.
	\end{itemize}
\end{proposition}

\begin{proof}
	(i) Let  $M\subseteq X$ be order bounded and let $(y_\alpha)_{\alpha\in A}$ be a net in $T[M]$. Then there is a net $(x_\alpha)_{\alpha\in A}$ in $M$ with $y_\alpha=Tx_\alpha$, for every $\alpha\in A$. As $T$ is order compact, there is a subnet $(z_{\gamma})_{\gamma\in \Gamma}$ of $(x_\alpha)_{\alpha\in A}$ such that the net $(Tz_\gamma)_{\gamma\in \Gamma}$ is $o_3$-convergent. Then, $(Tz_\gamma)_{\gamma\in \Gamma}$ is an order Cauchy subnet of  $(y_\alpha)_{\alpha\in A}$. Hence, $T[M]$ is order pre-compact in $Y$.
	
	(ii) Let $(x_\alpha)_{\alpha\in A}$ be an order bounded net in $X$ and let $M:=\left\{x_\alpha;\ \alpha\in A\right\}$. By assumption, $T[M]$ is order pre-compact, hence the net $(Tx_\alpha)_{\alpha\in A}$ has an order Cauchy subnet, which $o_3$-converges, as $Y$ is Dedekind complete. Thus, $T$ is order compact.
\end{proof}	

If $Y$ is a pre-Riesz space embedded in a vector lattice cover, we have the following compatibility result.

\begin{proposition}\label{pro:order_comp_vlc}
	Let $Y$ be a pre-Riesz space and $(F,j)$ a vector lattice cover of $Y$. 
	\begin{itemize}
		\item[(i)] $M\subseteq Y$ is order bounded if and only if $j[M]\subseteq F$ is order bounded.
		\item[(ii)] A linear operator $T\colon X\to Y$ is order bounded if and only if $j\circ T\colon X\to F$ is order bounded.
		\item[(iii)] If $T\colon X\to Y$ is order compact, then $j\circ T\colon X\to F$ is order compact. 
	\end{itemize}
	
\end{proposition}
\begin{proof}
	(i) If $M\subseteq Y$ is order bounded, then, clearly, $j[M]$ is order bounded. Let $j[M]$ be order bounded, i.e., there is $u\in F$ such that, for every $x\in M$, we have that $-u\leq j(x)\leq u$. As $j[Y]$ is majorizing in $F$, there is $y\in Y$ such that $j(y)\geq u$. Hence, for every $x\in M$, it holds $-j(y)\leq j(x)\leq j(y)$, which implies that $M$ is order bounded.
	
	(ii) If $T$ is order bounded, then, clearly, $j\circ T$ is order bounded.
		Let $j\circ T$ be an order bounded operator and  $M\subseteq X$ an order bounded set. Then $j[T[M]]$ is order bounded, hence, by (i), $T[M]$ is order bounded.
		
		(iii) The statement is an immediate consequence of Remarks \ref{rem:oopositive}, \ref{rem:emb_o_cont} and Proposition \ref{lem:composition_1}(i).
\end{proof}

A slight modification of \cite[Theorem 2]{AzoBenA2023} gives the following result, where the line of the proof follows the one of Proposition \ref{pro:bono}. 

\begin{theorem} 
	\label{the:ocomp_obounded}
	Let $X$ be an ordered vector space and $Y$ a pre-Riesz space. If the operator $T\colon X\to Y$ is order compact, then $T$ is order bounded.
\end{theorem}
\begin{proof}
	Let $(F,j)$ be a vector lattice cover of $Y$. First, we show that $j\circ T\colon X\to F$ is order bounded. Assume the contrary, then there is $a\in X_+$ such that $(j\circ T)([0,a])$ is not bounded. For every $u\in A:=F_+$, there is $x_u\in [0,a]$ such that 
	\begin{equation}\label{eq:1}
		|(j\circ T)(x_u)|\not\leq u.\end{equation} 
	By Proposition \ref{pro:order_comp_vlc}(iii), $j\circ T$ is order compact.
	As the net  $(x_u)_{u\in A}$
 is order bounded, there exists a directed set $B$, an increasing  cofinal map $\varphi\colon B\to A$ and $z\in F$ such that the net $((j\circ T)(x_{\varphi(\beta)}))_{\beta \in B}$ $o_3$-converges to $z$. 
 By Lemma \ref{lem:oconvobdd}, 
 there is $\beta_0\in B$ and $v\in F_+$ such that, for every $\beta\geq \beta_0$, we have \begin{equation}\label{eq:2}|(j\circ T)(x_{\varphi(\beta)})|\leq v.
 \end{equation} As $B$ is directed and $\varphi$ is cofinal, there is $\beta_1\in B$ with $\beta_1\geq \beta_0$ and $\varphi(\beta_1)\geq v$. By \eqref{eq:1}, we have $|(j\circ T)(x_{\varphi(\beta_1)})|\not\leq \varphi(\beta_1)$ and, hence, $|(j\circ T)(x_{\varphi(\beta_1)})|\not\leq v$, a contradiction to \eqref{eq:2}. Thus, $j\circ T\colon X\to F$ is order bounded. By Proposition \ref{pro:order_comp_vlc}(ii), $T$ is order bounded.	
\end{proof}

The following simple example shows that an operator with finite rank is not order bounded and therefore not order compact, in general.
\begin{example} Let $\ell_0^\infty$ be the vector space of all finally constant sequences.
	 The functional $f\colon \ell_0^\infty\to\mathbb{R}$, $x=(x_n)_{n\in\mathbb{N}}\mapsto \sum_{n=1}^\infty n(x_n-\lim_{n\to\infty}x_n)$
	 is not order bounded.
\end{example}

\begin{proposition}
	\label{pro:finite_rank}
	If $Y$ is an Archimedean pre-Riesz space and $T\colon X\to Y$ is order bounded and has finite rank, then $T$ is order compact.
\end{proposition}
\begin{proof}
	Let $(b_1,\ldots,b_n)$ be a basis of $T[X]$. As $Y$ is directed, there are $c_k, d_k\in Y_+$ for every $k\in\{1,\ldots, n\}$ such that $b_k=c_k-d_k$. The space $Y_0:=\mathrm{span}\{c_1,\ldots,c_n,d_1,\ldots,d_n\}$ is Archimedean, directed, and finite-dimensional. By \cite[Propositions 1.5.11 and 1.5.13]{KalGaa2019}, $Y_0$ contains an order unit $u$, and we can consider the order unit norm $\left\|\cdot\right\|_u$ on $Y_0$. Let $(x_\alpha)_\alpha$ be an order bounded net in $X$. Then $(Tx_\alpha)_\alpha$ is an order bounded net in $Y_0$, hence it is $\left\|\cdot\right\|_u$-bounded. 
	The map $\Phi\colon \mathbb{R}^n\to T[X]$, $(\lambda_1,\ldots,\lambda_n)\mapsto \sum_{i=1}^n \lambda_ib_i$ is bijective, hence $\Phi^{-1}$ is continuous. Therefore, $(\Phi^{-1}(Tx_\alpha))_\alpha$ is bounded in $\mathbb{R}^n$, which implies that there is a convergent subnet   $(\Phi^{-1}(Tx_{\varphi(\beta)}))_\beta$. Consequently, $(Tx_{\varphi(\beta)})_\beta$ is a convergent subnet of $(Tx_\alpha)_\alpha$.
\end{proof}

Observe that order continuity and order compactness are independent notions, see the following two examples.

\begin{example} We provide a positive operator that is order compact but not order continuous. Consider the sequence space $X:=\mathrm{c}(\mathbb{N}):=\{x\colon \mathbb{N}\to\mathbb{R}; \ x \mbox{ converges}\}$ and $f\colon X\to \mathbb{R}$, $x\mapsto \lim_{k\to\infty}x(k)$. As $f$ is bounded and has finite rank, Proposition \ref{pro:finite_rank} yields that $f$ is order compact. For every $n\in\mathbb{N}$, define $x^{(n)}(k)=0$ for $k< n$ and $x^{(n)}(k)=1$ otherwise. Then $x^{(n)}\downarrow 0$ and $f(x^{(n)})=1$ for every $n\in\mathbb{N}$, hence $f(x^{(n)})$ does not converge to $0$. Consequently, $f$ is not order continuous. 
\end{example}

\begin{example}
	The identity map $I\colon \mathrm{L}^\infty[0,1]\to \mathrm{L}^\infty[0,1]$
is a positive order continuous operator but not order compact, by Example 
	\ref{exa:IdOp}.
	\end{example}

	\begin{proposition}\label{pro:oben}
	Let $X$ be an ordered vector space and $E$ a Dedekind complete atomic vector lattice.
	Then every order bounded linear operator $T\colon X\to E$ is order compact.
\end{proposition}
\begin{proof}
	Let $\left(x_\alpha\right)_{\alpha\in A}$ be an order bounded net. As $T$ is order bounded, the net $\left(Tx_{\alpha}\right)_{\alpha\in A}$ is order bounded and, hence, contained in an order interval $V$. As $V$ is order bounded and $o_3$-closed, $V$ is order compact by Corollary \ref{cor:Dedatomic}. Therefore,  $\left(Tx_{\alpha}\right)_{\alpha\in A}$ has an $o_3$-convergent subnet.
\end{proof}


\begin{example}
	Let $1\leq p \leq \infty$ and let $X$ be an ordered vector space. Then every order bounded linear operator $T\colon X\to l^p(\mathbb{N})$  is order compact, by Proposition \ref{pro:oben}.
\end{example}
\begin{remark}
	Let $X$ be a pre-Riesz space and $(E,i)$ a vector lattice cover of $X$.
	\begin{itemize}
		\item[(i)] If $M\subseteq X$ is order compact, then $i[M]$ is an order compact subset of $E$. Indeed, let $(y_\alpha)_{\alpha\in A}$ be a net in $i[M]$. Then, for every $\alpha\in A$, there is $x_\alpha\in M$ such that $y_\alpha=i(x_\alpha)$. As $M$ is order compact, there exist $x\in M$ and a subnet $(z_\beta)_{\beta\in B}$ of $(x_\alpha)_{\alpha\in A}$ with $z_\beta\xrightarrow{o_3}x$. Then $(i(z_\beta))_{\beta\in B}$ is a subnet of $(y_\alpha)_{\alpha\in A}$ which $o_3$-converges to $i(x)$, by Remark \ref{rem:Riesz_compl_o_compact}. Consequently, order compact sets satisfy the extension property in  \cite[Section 2.8]{KalGaa2019}.		
		\item[(ii)] The restriction property in \cite[Section 2.8]{KalGaa2019} is not satisfied for order compact sets, even if $X$ is pervasive. Indeed, consider $X:=\mathrm{C}^1[0,1]$ and $E:=\mathrm{C}[0,1]$ with $i\colon X\to E$, $x\mapsto x$. Note that uniform convergence in $E$ implies $o_3$-convergence.  Choose $y\in E\setminus X$, e.g., $y\colon t\mapsto\min\{t,1-t\}$, and a sequence $(x_n)_{n\in\mathbb{N}}$ in $X$ that converges uniformly to $y$.
		The set $M:=\{x_n;\, n\in\mathbb{N}\}\cup \{y\}$ is order compact in $E$, but $M_0:=\{x\in X;\,i(x)\in M\}=\{x_n;\,n\in\mathbb{N}\}$ is not order compact in $X$. Indeed, assume the contrary. Then the sequence $(x_n)_{n\in\mathbb{N}}$ has a subnet $(z_\beta)_{\beta\in B}$ which $o_3$-converges in $X$ to $z\in M_0$. 
		This implies  $o_3$-convergence in $E$ to $z$, by Remark \ref{rem:Riesz_compl_o_compact}. 
		Furthermore, $(z_\beta)_{\beta\in B}$ converges uniformly to $y$, hence it also $o_3$-converges to $y$. This implies $z=y$, a contradiction, as $y\not\in M_0$.		
		\item[(iii)] The map $i$ is not order compact, in general. Indeed, consider $X:=\mathrm{L^ p}([0,1])$ with $1\leq p\leq \infty$, $E:=X$, and $i\colon X\to E$ the identity map. Due to 
		Example \ref{exa:Rademacher}, the sequence $(r_n)_{n\in\mathbb{N}}$ of Rademacher functions in $X$ is order bounded and does not have an $o_3$-convergent subnet. 
	\end{itemize}
\end{remark}

Next, we discuss the relation between norm compact operators and order compact operators on ordered normed spaces. 

\begin{proposition}
	Let $(X,X_+,\left\|\cdot\right\|_X)$ and $(Y,Y_+,\left\|\cdot\right\|_Y)$ be ordered normed spaces and $T\colon X\to Y$ a linear operator.
	\begin{itemize}
		\item[(i)] Let the norm on $X$ be semimonotone and $Y$ an order unit space. If $T$ is norm compact then $T$ is order compact.
		\item[(ii)] Let $X$ be an order unit space and let $Y$ have an order continuous semimonotone norm. If $T$ is order compact then $T$ is norm compact.
	\end{itemize}
\end{proposition}
\begin{proof}
(i) Let $(x_\alpha)_{\alpha\in A}$ be an order bounded net in $X$. As $\left\|\cdot\right\|_X$ is semimonotone,  	$(x_\alpha)_{\alpha\in A}$ is norm bounded. Since $T$ is norm compact, there is a subnet $\left(z_\beta\right)_{\beta\in B}$ of $\left(x_\alpha\right)_{\alpha\in A}$ such that $\left(Tz_\beta\right)_{\beta\in B}$ norm converges to $y\in Y$. Considering an order unit $u$ in $Y$, there is a net $\left(\lambda_\beta\right)_{\beta\in B}$ in $(0,\infty)$ such that $\lambda_\beta\to 0$ and $\pm \left(Tz_\beta-y\right)\leq \lambda_\beta u$.
The net $\left(\mu_\beta\right)_{\beta\in B}$ defined by $\mu_\beta:=\sup\{\lambda_\gamma; \gamma\in B_{\geq \beta}\}\geq \lambda_\beta$ is decreasing to $0$. 
Therefore, $\left(Tz_\beta\right)_{\beta\in B}$ is relatively uniformly convergent and, hence, $o_1$-convergent. By Proposition \ref{pro:oocompact}, $T$ is order compact.

(ii) Let $\left(x_\alpha\right)_{\alpha\in A}$ be a norm bounded net in $X$. As the norm in $X$ is an order unit norm, $\left(x_\alpha\right)_{\alpha\in A}$  is order bounded. As $T$ is order compact, there is a subnet $\left(z_\beta\right)_{\beta\in B}$ of $\left(x_\alpha\right)_{\alpha\in A}$ such that $\left(Tz_\beta\right)_{\beta\in B}$ $o_1$-converges to $y\in Y$. Hence, there is a net $\left(v_\beta\right)_{\beta\in B}$ decreasing to $0$ such that, for every $\beta\in B$, $\pm(Tz_\beta-y)\leq v_\beta$. Since $\inf\left\{v_\beta;\beta\in B\right\}=0$ and the norm in $Y$ is order continuous, we obtain $\inf\{\|v_\beta\|_Y;\beta \in B\}=0$. In $Y$, the norm is semimonotone, i.e., there is $M\in(0,\infty)$ with $\|v\|\leq M\|w\|$ whenever $0\leq v\leq w$.

Let $\varepsilon>0$. There is $\beta_0\in B$ such that $\|v_{\beta_0}\|\leq \frac{\varepsilon}{(2M+1)M}$. For every $\beta\in B_{\geq \beta_0}$, we have $0\leq v_\beta\leq v_{\beta_0}$ and $0\leq Tz_\beta-y+v_\beta\leq 2v_\beta$, hence
\begin{align*}\left\|Tz_\beta-y\right\|&=\left\|Tz_\beta-y+v_\beta-v_\beta\right\|\leq \left\|Tz_\beta-y+v_\beta\right\|+\left\|v_\beta\right\|\\
&\leq (2M+1)\left\|v_\beta\right\|\leq (2M+1)M\left\|v_{\beta_0}\right\|\leq \varepsilon.\end{align*}
Hence, $\left(Tz_\beta\right)_{\beta\in B}$ norm converges to $y$. Consequently, $T$ is norm compact.
\end{proof}



\section{Pre-Riesz spaces are lattice-normed spaces}

Compact operators in lattice-normed spaces are studied, e.g., in \cite{AydEmeOezMar2018}. We recall the relevant notions in the subsequent definitions.
Let $X$ be a real vector space and $(E,E_+)$ a real Archimedean vector lattice. A map $p\colon X\to E_+$  that satisfies 
\begin{itemize}
	\item[(i)] $\forall x\in X\colon p(x)=0\Rightarrow x=0$,
	\item[(ii)]  $\forall x, y\in X\colon p(x+y)\leq p(x)+p(y)$,
	\item[(iii)] $\forall x\in X, \lambda \in\mathbb{R}\colon p(\lambda x)=|\lambda|p(x)$,
\end{itemize}
is called a \emph{vector norm}. In this case, $(X,p,E)$ is called a \emph{lattice-normed space}.
\begin{definition} \label{def:conv_LNS}
	Let $(X,p,E)$ be a lattice-normed space.
	\begin{itemize}
		\item[(i)] A set $M\subseteq X$ is said to be \emph{$p$-bounded} if there is $v\in E_+$ such that $p[M]\subseteq [0,v]$.
		\item[(ii)] A net $(x_{\alpha})_{\alpha\in A}$ in $X$ is called \emph{$p$-convergent} to $x\in X$
		if there is a  net $(v_\beta)_{\beta\in B}$ in $E_+$ with $v_\beta\downarrow 0$ and, for every $\beta\in B$, there is $\alpha_0\in A$ such that, for all $\alpha\in A $ with $\alpha\geq \alpha_0$, one has $p(x-x_\alpha)\leq v_\beta$. In this case, we write $x_\alpha \xrightarrow{\text{$p$}} x$.
		\item[(iii)] $p$ is called \emph{decomposable} if, for every $x\in X$ and $e_1, e_2\in E_+$ with $p(x)=e_1+e_2$, there exist $x_1,x_2\in X$ such that $x=x_1+x_2$, $p(x_1)=e_1$, and $p(x_2)=e_2$.
		\item[(iv)] A net $(x_{\alpha})_{\alpha\in A}$ in $X$ is called \emph{$p$-Cauchy} if there is a  net $(v_\beta)_{\beta\in B}$ in $E_+$ with $v_\beta\downarrow 0$ and, for every $\beta\in B$, there is $\alpha_0\in A$ such that, for all $\alpha, \gamma\in A $ with $\alpha, \gamma\geq \alpha_0$, one has $p(x_\gamma-x_\alpha)\leq v_\beta$.
		\item[(v)] $X$ is called \emph{$p$-complete} if every $p$-Cauchy net $p$-converges, and \emph{sequentially $p$-complete}, if every $p$-Cauchy sequence $p$-converges.
	\end{itemize}
\end{definition}

\begin{remark}\label{rem:p-conv} 
	\begin{itemize}
		\item[(i)]
			It is straightforward that
	a net $(x_{\alpha})_{\alpha\in A}$ in $X$ is $p$-convergent to $x\in X$ if and only if the net $(p(x-x_\alpha))_{\alpha\in A}$ is $o_3$-convergent to $0$ in $E$. Hereby, the map $\eta\colon B\to A$ as in Definition \ref{def:o-conv} (iii) is given by $\beta\mapsto\alpha_0$.
	
	\item[(ii)] If $E$ is Dedekind complete, then $o_3$-convergence is equivalent to $o_2$-convergence, see, e.g., \cite[Proposition 3.12]{HauKal2021}. In this case, in Definition \ref{def:conv_LNS} (ii), one can take $A=B$ and 
	\begin{equation}\label{equ:o-conv}
	v_\alpha:=\sup\left\{p(x-x_\gamma);\, \gamma\geq \alpha\right\}.
	\end{equation}
\end{itemize}	
\end{remark}
Nets in lattice-normed spaces have the expected properties.
\begin{lemma} \label{lem:prop_lns_nets}
	Let $(X,p,E)$ be a lattice-normed space and $(x_\alpha)_{\alpha\in A}$ a net in $X$. 
	\begin{itemize}
		\item[(i)] If $(x_\alpha)_{\alpha\in A}$ $p$-converges then $(x_\alpha)_{\alpha\in A}$ is $p$-Cauchy.
		\item[(ii)] If $(x_\alpha)_{\alpha\in A}$ is $p$-Cauchy, then there exists $\alpha_0\in A$ such that $\left\{x_\alpha;\ \alpha\in A_{\geq \alpha_0}\right\}$ is $p$-bounded.
		\item[(iii)] 
		If $(x_\alpha)_{\alpha\in A}$ $p$-converges to some $x\in X$, then every subnet of $(x_\alpha)_{\alpha\in A}$ $p$-converges to $x$.
		\item[(iv)]
		If $(x_\alpha)_{\alpha\in A}$ is $p$-Cauchy with a  subnet that $p$-converges to some $x\in X$, then  $(x_\alpha)_{\alpha\in A}$  $p$-converges to $x$.
	\end{itemize}
\end{lemma}
\begin{proof}
	(i) and (ii) are straightforward. For the convenience of the reader, we include the proofs for (iii) and (iv). 
	
	(iii) Let $x\in X$ and $(v_\beta)_{\beta\in B}$ be a net in $E$ with $v_\beta\downarrow 0$ and, for every $\beta\in B$, there is $\alpha_\beta\in A$ such that, for every $\alpha\geq\alpha_\beta$, one has $p(x_\alpha-x)\leq v_\beta$. Let $(y_\gamma)_{\gamma\in C}$ be a subnet  of $(x_\alpha)_{\alpha\in A}$ and let $\varphi\colon C\to A$ be an increasing cofinal map with $y_\gamma=x_{\varphi(\gamma)}$ for every $\gamma\in C$. Let $\beta \in B$. As $\varphi$ is cofinal, there is $\gamma_\beta\in C$ such that $\varphi(\gamma_\beta)\geq \alpha_\beta$. As $\varphi$ is increasing, for every $\gamma\geq \gamma_\beta$, one has
	\[p(y_\gamma-x)=p(x_{\varphi(\gamma)}-x)\leq v_\beta.\]
	Hence, $(y_\gamma)_{\gamma\in C}$ $p$-converges to $x$.
	
	(iv) Let $(v_\beta)_{\beta\in B}$ be a net in $E$ with $v_\beta\downarrow 0$ and, for every $\beta\in B$, there is $\alpha_\beta\in A$ such that, for every $\alpha,\alpha'\geq\alpha_\beta$, one has $p(x_\alpha-x_{\alpha'})\leq v_\beta$. Let $x\in X$, let $(y_\gamma)_{\gamma\in C}$ be a subnet  of $(x_\alpha)_{\alpha\in A}$ with an increasing cofinal map $\varphi\colon C\to A$ such that $y_\gamma=x_{\varphi(\gamma)}$ for every $\gamma\in C$, and let $(w_\delta)_{\delta\in D}$ be a net in $E$ with $w_\delta\downarrow 0$ and, for every $\delta\in D$, there is $\gamma_\delta\in C$ such that $p(y_\gamma-x)\leq w_\delta$ for every $\gamma\geq \gamma_\delta$. Consider the net $(v_\beta+w_\delta)_{(\beta,\delta)\in B\times D}$ in $E$, where $B\times D$ is ordered componentwise. Then $v_\beta+w_\delta\downarrow 0$ in $E$. Let $(\beta,\delta)\in B\times D$. As $\varphi$ is cofinal, there exists $\delta_\beta\in D$ with $\delta_\beta\geq \delta$ such that $\varphi(\gamma_{\delta_\beta})\geq \alpha_\beta$. For every $\alpha\geq \varphi(\gamma_{\delta_\beta})$, we then have
	\[p(x_\alpha-x)\leq p(x_\alpha-x_{\varphi(\gamma_{\delta_\beta})})+p(x_{\varphi(\gamma_{\delta_\beta})}-x)\leq v_\beta+p(y_{\gamma_{\delta_\beta}}-x)\leq v_\beta+w_\delta.\]
	Hence, $(x_\alpha)_{\alpha\in A}$  $p$-converges to $x$.
\end{proof}	

Later on, we will need the following basic properties of Cartesian products of lattice-normed spaces.
\begin{lemma}\label{lem:lala}
	Let $(X_1,p_1,E_1)$ and $(X_2,p_2,E_2)$ be lattice-normed spaces.
	\begin{itemize}
		\item[(i)] $(X_1\times X_2,p,E_1\times E_2)$ with $p\colon  (x_1,x_2)\mapsto \left(p_1(x_1),p_2(x_2)\right)$ is a lattice-normed space.
		\item[(ii)] If $X_1$ is $p_1$-complete and $X_2$ is $p_2$-complete, then $X_1\times X_2$ is $p$-complete.
	\end{itemize}
\end{lemma}
\begin{proof} (i) is straightforward. To show (ii), let $(x_\alpha)_{\alpha\in A}$ be a $p$-Cauchy net in $X_1\times X_2$. For every $\alpha\in A$, let $u_\alpha\in X_1$ and $v_\alpha\in X_2$
 be such that $x_\alpha=(u_\alpha,v_\alpha)$. As 
 $(p(x_\alpha)-p(x_\gamma))_{(\alpha,\gamma)\in A\times A}\xrightarrow{o_3}0$ in $E_1\times E_2$, it follows that 
 $(p_1(u_\alpha)-p_1(u_\gamma))_{(\alpha,\gamma)\in A\times A}\xrightarrow{o_3}0$ in $E_1$ and $(p_2(v_\alpha)-p_2(v_\gamma))_{(\alpha,\gamma)\in A\times A}\xrightarrow{o_3}0$ in $E_2$, hence the net $(u_\alpha)_{\alpha\in A}$ is $p_1$-Cauchy and the net $(v_\alpha)_{\alpha\in A}$ is $p_2$-Cauchy. Since $X_i$ is $p_i$-complete for $i\in\{1,2\}$, there exist $u\in X_1$ and $v\in X_2$ such that $p_1(u_\alpha-u)\xrightarrow{o_3}0$ in $E_1$ and $p_2(v_\alpha-v)\xrightarrow{o_3}0$ in $E_2$, which means that $p(x_\alpha-(u,v))\xrightarrow{o_3}0$ in $E_1\times E_2$. Thus, $X_1\times X_2$ is $p$-complete. 
 \end{proof}

Consider now a pre-Riesz space $X$ and a vector lattice cover $(E,i)$ of $X$. 
If $X$ is Archimedean, then $E$ is an Archimedean vector lattice, see \cite[Proposition 2.4.12]{KalGaa2019}.

\begin{proposition}\label{pro:pre-Riesz_LNS}
	Let $X$ be an Archimedean pre-Riesz space and  $(E,i)$ a vector lattice cover of $X$ with modulus $\left|\cdot\right|$. Let  
	\begin{equation}\label{equ:pre-Riesz-p}
		p\colon X\to E_+, \quad x\mapsto|i(x)|.
	\end{equation} 
	\begin{itemize}
		\item[(i)] $(X,p,E)$ 
		is a lattice-normed space.
		\item[(ii)] $M\subseteq X$ is order bounded if and only if $M$ is $p$-bounded.
		\item[(iii)] A net $(x_{\alpha})_{\alpha\in A}$ in $X$ is $p$-convergent to $x\in X$ if and only if the net $(i(x_{\alpha}))_{\alpha\in A}$ in
		$E$ is $o_3$-convergent to $i(x)\in E$. 
		\item[(iv)] A net $(x_{\alpha})_{\alpha\in A}$ in $X$ is $p$-Cauchy if and only if the net $(i(x_{\alpha}))_{\alpha\in A}$ in
		$E$ is order Cauchy. 
		\item[(v)] If $X$ is, in addition, pervasive, a net $(x_{\alpha})_{\alpha\in A}$ in $X$ is $p$-convergent to $x\in X$ if and only if $x_\alpha\xrightarrow{o_3}x$.
		\item[(vi)] If $X$ is, in addition, pervasive, a net $(x_{\alpha})_{\alpha\in A}$ in $X$ is $p$-Cauchy if and only if $(x_{\alpha})_{\alpha\in A}$ is order Cauchy.
	\end{itemize}
\end{proposition}
\begin{proof}
	The statement in (i) is straightforward, and (ii) is valid as $X$ is majorizing in $E$. The statement in (iii) follows immediately from Remark \ref{rem:p-conv}. 
	
To establish (iv), let $(x_{\alpha})_{\alpha\in A}$ be a $p$-Cauchy net in $X$. Then there is a net $(v_\beta)_{\beta\in B}$ in $E$ with $v_\beta\downarrow 0$ such that, for every $\beta \in B$, there is $\alpha_\beta\in A$ with
\[\left|i(x_\alpha-x_\gamma)\right|\leq v_\beta\]
for every $\alpha,\gamma\geq \alpha_\beta$. In other words, for every $(\alpha, \gamma)\in A\times A$ with $(\alpha,\gamma)\geq (\alpha_\beta,\alpha_\beta)$ we have $\left|i(x_\alpha)-i(x_\gamma)\right|\leq v_\beta$, which means that the net $\left(i(x_\alpha)-i(x_\gamma)\right)_{(\alpha,\gamma)\in A\times A}$ converges to $0$ in $E$. We conclude that $(i(x_{\alpha}))_{\alpha\in A}$ is order Cauchy in $E$. 
	
	Conversely, let $(i(x_{\alpha}))_{\alpha\in A}$ be order Cauchy in $E$. 
	Then the net $\left(i(x_\alpha)-i(x_\gamma)\right)_{(\alpha,\gamma)\in A\times A}$ converges to $0$ in $E$, and, by (iii), the net $\left(x_\alpha-x_\gamma\right)_{(\alpha,\gamma)\in A\times A}$ $p$-converges to $0$ in $X$. Then  there is a net $(v_\beta)_{\beta\in B}$ in $E$ with $v_\beta\downarrow 0$ such that, for every $\beta \in B$, there is $\alpha_\beta\in A$ with
	\[\left|i(x_\alpha-x_\gamma)\right|\leq v_\beta\]
	for every $\alpha,\gamma\geq \alpha_\beta$, which yields that the net $(x_\alpha)_{\alpha\in A}$
is $p$-Cauchy.
	
The statement in (v) is a direct consequence of (iii) and Proposition \ref{pro:pervasive_o3}, and (vi) follows from (iv) and Proposition \ref{pro:pervasive_o3}.
	\end{proof}
\begin{remark}
	Proposition \ref{pro:pre-Riesz_LNS}(v) is not true, in general, if $X$ is not pervasive. Indeed,  $\left(e^{(m)}\right)_{m\in\mathbb{N}}$ in Example \ref{exa:counterexaoconv} $p$-converges to $0$, but does not $o_3$-converge in $X:=Z$.
\end{remark}

For an Archimedean pre-Riesz space, its properties as a lattice-normed space are closely related to its order theoretic properties. 
\begin{proposition} 
	\label{pro:pdecpcomplete}
	Let $(X,p,E)$ be as in Proposition \ref{pro:pre-Riesz_LNS}.
	\begin{itemize}
		\item[(i)] If $p$ is decomposable then $X$ is a vector lattice.
		\item[(ii)] If $X$ is finite-dimensional then $X$ is $p$-complete.
		\end{itemize}
		Let $X$ be, in addition, a vector lattice that is order dense in a vector lattice $E$, i.e., we consider the vector lattice cover $(E,i)$ where $i$ is the identity.
		\begin{itemize}
			\item[(iii)] If $X=E$, then $X$ is $p$-decomposable.
		\item[(iv)] $X$ is $p$-complete if and only if $X$ is Dedekind complete. 
		\item[(v)] $X$ is sequentially $p$-complete if and only if $X$ is $\sigma$-Dedekind complete. 
	\end{itemize}
\end{proposition}

\begin{proof}
	(i) Let $x\in X$. Then $p(x)=|i(x)|=i(x)^++i(x)^-$. As $p$ is decomposable, there are $x_1,x_2\in X$ such that $x=x_1+x_2$, $p(x_1)=i(x)^+$, $p(x_2)=i(x)^-$. Denote $y:=i(x)$, $y_1:=i(x_1)$, $y_2:=i(x_2)$. Then $y=y_1+y_2$, $|y_1|=y^+$, $|y_2|=y^-$.
	As $-y_1,y_1\leq y^ +$ and $-y_2,y_2\leq y^-$, we have 
	\[0\leq y^+-y_1\leq 2y^+\ \mbox{ and } 0\leq y^-+y_2\leq 2y^-,\]
	thus $y^+-y_1$ and $y^-+y_2$ are disjoint. Then
	\[\left|(y^+-y_1)+(y^-+y_2)\right|=\left|(y^+-y_1)-(y^-+y_2)\right|=|y-y|=0\]
	and $0\leq y^+-y_1\leq (y^+-y_1)+(y^-+y_2)=0$, $0\leq y^-+y_2\leq (y^+-y_1)+(y^-+y_2)=0$.
	Therefore, $y^+=y_1$ and $y^-=-y_2$. Hence, $i(x)$ has a modulus in $i[X]$, namely 
	\[|i(x)|=i(x)^++i(x)^-=i(x_1)-i(x_2)=i(x_1-x_2).\]
	It follows that $i[X]$ is a vector lattice, thus $X$ is a vector lattice.
		
	(ii) Let $(x_\alpha)_{\alpha\in A}$ be a $p$-Cauchy net in $X$. By Lemma \ref{lem:prop_lns_nets}(ii), there exists  $\alpha_0\in A$ such that $\left\{x_\alpha;\ \alpha\in A_{\geq \alpha_0}\right\}$ is $p$-bounded, and,
	by Proposition \ref{pro:pre-Riesz_LNS}(ii), order bounded. Lemma \ref{lem:findim}(ii) implies that there are a subnet $\left(y_\beta\right)_{\beta\in B}$ of $(x_\alpha)_{\alpha\in A}$ and $x\in X$ such that $y_\beta\xrightarrow{o_1}x$.
	By Remark \ref{rem:Riesz_compl_o_compact}, we obtain $i(y_\beta)\xrightarrow{o_1}i(x)$, i.e., there is a net $(v_\beta)_{\beta\in B}$ in $E$ with $v_\beta\downarrow 0$ such that, for every $\beta \in B$, one has 
	\[p(y_\beta-x)=|i(y_\beta)-i(x)|\leq v_\beta.\]
	Therefore, $(y_\beta)_{\beta\in B}$ $p$-converges to $x$. By Lemma \ref{lem:prop_lns_nets}(iv), the net $(x_\alpha)_{\alpha\in A}$ $p$-converges to $x$.

	In (iii), (iv), and (v), we have the lattice-normed space $(X,p,E)$  with $p\colon x\mapsto |x|$.
	
	(iii)  Let $x\in X=E$ and $e_1,e_2\in X_+$ be such that  $|x|=e_1+e_2$. Then  $0\leq x^+\leq e_1+e_2$ and $0\leq x^-\leq e_1+e_2$. Thus, by the Riesz decomposition property of $X$, there are $u_1,u_2,v_1,v_2\in X_+$ such that 
	\[x^+=u_1+u_2,\quad x^-=v_1+v_2,\quad u_1,v_1\leq e_1,\quad u_2,v_2\leq e_2.\]
	Define $x_1:=u_1-v_1$ and $x_2:=u_2-v_2$. Then
	\[x_1+x_2=u_1+u_2-(v_1+v_2)=x^+-x^-=x.\]
	Since $u_1\wedge v_1\leq x^+\wedge x^-=0$ we have that $u_1$ and $v_1$ are disjoint, therefore
	\[|x_1|=|u_1-v_1|=|u_1+v_1|=u_1+v_1\] and $0\leq u_1+v_1=u_1\vee v_1\leq e_1$. Similarly, $|x_2|=u_2+v_2$ and $0\leq u_2+v_2\leq e_2$. Hence,
	\[e_1+e_2=|x|=x^++x^-=u_1+u_2+v_1+v_2\leq u_1+u_2+e_2\leq e_1+e_2,\]
	which implies $u_1+v_1=e_1$ and $u_2+v_2=e_2$. Thus, $|x_1|=e_1$ and $|x_2|=e_2$, which yields that $p$ is decomposable.
	
	(iv) 	By Proposition \ref{pro:sigma_Ded}, $X$ is Dedekind complete if and only if every order-Cauchy net is $o_3$-convergent. As $X$ is a vector lattice, $X$ is pervasive, and, by Proposition \ref{pro:pre-Riesz_LNS}(v) and (vi), the $p$-convergent nets and the $o_3$-convergent nets in $X$ are the same, and the $p$-Cauchy nets and the order Cauchy nets in $X$ are the same. Therefore, $X$ is Dedekind complete if and only if $X$ is $p$-complete. The proof of 
	(v) is similar.
\end{proof}

Proposition \ref{pro:pre-Riesz_LNS} motivates to recall results on operators in lattice-normed spaces and apply those to pre-Riesz spaces.

\begin{definition}
	Let $(X,p,E)$ and $(Y,q,F)$ be lattice-normed spaces. A linear operator $T\colon X\to Y$ is called
	\begin{itemize}
		\item[-]  \emph{bounded} if $T$ maps $p$-bounded subsets of $X$ to $q$-bounded subsets of $Y$, 
		\item[-] \emph{continuous} if, for every net $(x_\alpha)_{\alpha\in A}$ in $X$ that $p$-converges to $0$ in $X$, the net $(T(x_\alpha))_{\alpha\in A}$ $q$-converges to $0$ in $Y$.
		\item[-] \emph{sequentially compact}
		if, for every $p$-bounded sequence $(x_n)_{n\in\mathbb{N}}$ in $X$,
		the sequence $(T(x_n))_{n\in \mathbb{N}}$ has a $q$-convergent subsequence. 
		\item[-] \emph{compact} if, for every $p$-bounded net $(x_\alpha)_{\alpha\in A}$ in $X$,
		the net $(T(x_\alpha))_{\alpha\in A}$ has a $q$-convergent subnet. 
	\end{itemize}
\end{definition}
The subsequent result  is shown in \cite[Theorem 2]{AzoBenA2023}.
\begin{theorem}\label{the:compbounded}
	Every compact operator between lattice-normed spaces is bounded.
\end{theorem}


\begin{proposition}
	\label{pro:dolphin}
	Let $X,Y$ be Archimedean pre-Riesz spaces, let $p$ be given as in \eqref{equ:pre-Riesz-p}, and, analogously, let $(F,j)$ be a vector lattice cover of $Y$ and $q\colon Y\to F_+$, $y\mapsto|j(y)|$. Let $T\colon X\to Y$ be a linear operator.
	\begin{itemize}
		\item[(i)] $T$ is bounded if and only if $T$ is order bounded.
		\item[(ii)] 		$T$ is compact if and only if $j\circ T$ is order compact.
		\item[(iii)] If $T$ is order compact then $T$ is compact. 
		If $Y$ is, in addition, pervasive, then $T$ is order compact if and only if $T$ is compact.
		\item[(iv)] If $X$ and $Y$ are, in addition, pervasive, then $T$ is continuous if and only if $T$ is $o_3$-$o_3$-continuous.
		\item[(v)] If $T$ is a bounded finite-rank operator, then $T$ is compact.
	\end{itemize}
\end{proposition}

\begin{proof}
	(i)-(iv) are direct consequences of 
	 Proposition \ref{pro:pre-Riesz_LNS} and Remark \ref{rem:emb_o_cont}.
	
	(v)	Let $T$ be bounded and finite-rank, hence $j\circ T$ is finite-rank. By (i), $T$ is order bounded, thus Proposition \ref{pro:order_comp_vlc}(ii) implies that $j\circ T$ is order bounded.
		Proposition \ref{pro:finite_rank} yields that $j\circ T$ is order compact.
		Hence, by (ii), $T$ is compact.
\end{proof}

\begin{remark}\label{rem:findimcompact}
	The statement in  
	Proposition \ref{pro:dolphin} (iii) is also true in certain non-pervasive settings. In particular, let $Y$ be a finite-dimensional Archimedean pre-Riesz space. 
	Then $Y$ is pervasive if and only if it is a  vector lattice \cite[Corollary 4.14]{Glueck2021}. Nevertheless, $T\colon X\to Y$ is compact if and only if $T$ is order compact, in general.
	Indeed, $T$ has finite rank. If $T$ is compact, then, by  Theorem	 \ref{the:compbounded}, $T$ is bounded. By 	Proposition \ref{pro:dolphin}(i), $T$ is order bounded and, by Proposition \ref{pro:finite_rank}, $T$ is order compact. Conversely, if $T$ is order compact, then, by 
	Theorem \ref{the:ocomp_obounded}, $T$ is order bounded. By Proposition \ref{pro:dolphin}(i), $T$ is bounded, and by (v), $T$ is compact.
	
\end{remark}





\section{Limits of compact operators}


In this section, we study whether a limit of compact operators between lattice-normed spaces is compact. We give a specific version where the operators converge relatively uniformly. We will need the following diagonal principle for nets given in \cite{Azo2023}.

\begin{theorem}\label{the:Azouzi}
	Let $V$ be a non-empty set and $(v_\alpha)_{\alpha\in A}$ a net in $V$.
	Let $(P_n)_{n\in\mathbb{N}}$ be a sequence of properties of subnets of $(v_\alpha)_{\alpha\in A}$ that satisfy
	\begin{itemize}
		\item[(i)] if a subnet $(w_\beta)_{\beta\in B}$ of $(v_\alpha)_{\alpha\in A}$ has property $P_n$, then every subnet of $(w_\beta)_{\beta\in B}$ has property $P_n$,
		\item[(ii)] for every subnet $(w_\beta)_{\beta\in B}$ of $(v_\alpha)_{\alpha\in A}$, there is a subnet of  $(w_\beta)_{\beta\in B}$ that has property $P_n$.
	\end{itemize}
	Then there is a subnet $(w_\beta)_{\beta\in B}$ of $(v_\alpha)_{\alpha\in A}$ that has property $P_n$ for every $n\in\mathbb{N}$.
\end{theorem}

The following concept is studied, e.g., in \cite{AydEmeOezMar2018}.
Let $\left(  X,p,E\right)$ and $\left(
Y,q,F\right)$ be lattice-normed spaces.
A linear operator $T\colon X\to Y$ is called \emph{dominated} if there is a positive linear operator $S\colon E\to F$ such that, for every $x\in X$, one has
\[q(Tx)\leq S\left(p(x)\right).\]
Such an operator $S$ is called a \emph{dominant} of $T$. Denote by $\mathrm{maj}(T)$ the set of all dominants of $T$. Note that $\mathrm{maj}(T)$ is a convex subset of $\mathrm{L}_+(E,F)$. If in the set $\mathrm{maj}(T)$ there exists a least element, then this is called the \emph{exact dominant} and denoted by $|T|$. 

The set of all dominated operators is denoted by $M(X,Y)$. 
We assume that $p$ is  decomposable  and $F$ is Dedekind complete. Under these conditions,  in \cite[4.1.2]{Kus2000} it is shown that every dominated operator  has an exact
dominant. We define
\[\pi\colon M(X,Y)\to \mathrm{L}^\mathrm{r}(E,F),\quad T\mapsto|T|.\]
It then turns out that the triple
$\left(  M\left(  X,Y\right)  ,\pi,\mathrm{L}^{\mathrm{r}}\left(  E,F\right)  \right)$ is a
lattice-normed space. 
Let $\left(  T_{\alpha}\right)_{\alpha\in A}  $ be a net in
$M\left(  X,Y\right)  $.  By definition, $T_{\alpha}\overset{\mathrm{\pi}}{\longrightarrow}T
$ in $M\left(  X,Y\right)  $ if and only if $\left\vert T_{\alpha
}-T\right\vert \overset{o_3}{\longrightarrow}0$ in $\mathrm{L}^{\mathrm{r}}\left(  E,F\right)
$. 
Similarly, we say that $T_{\alpha}\overset{\mathrm{ru-\pi}}{\longrightarrow}T
$ in $M\left(  X,Y\right)  $ whenever $\left\vert T_{\alpha
}-T\right\vert$ converges relatively uniformly to $0$ in $\mathrm{L}^{\mathrm{r}}\left(  E,F\right)
$. 
In \cite[Theorem 5]{AydEmeOezMar2018} it is shown that, if $Y$ is sequentially $q$-complete and 
$\left(  T_{n}\right)  $ is a sequence of sequentially compact operators
that $\pi$-converges in $M\left(  X,Y\right)  $ to $T$, then $T $ is sequentially
compact. Next, we give a version for compact operators.

\begin{theorem}\label{the:main}
	Let $\left(  X,p,E\right)$ and $(Y,q,F)$ be lattice normed spaces with $p$ decomposable, $Y$ sequentially $q$-complete, and $F$ Dedekind complete. Let $\left(  T_{n}\right)_{n\in \mathbb{N}}  $ be a sequence of compact operators in
	$M\left(  X,Y\right)$ and let $T\in M\left(  X,Y\right)$ be such that $T_n\overset{\mathrm{ru-}\pi}{\longrightarrow}T$. Then $T$ is compact.
\end{theorem}
\begin{proof} By the relatively uniform convergence, there exists $S\in \mathrm{L}^\mathrm{r}(E,F)$ and a real sequence $(\varepsilon_n)_{n\in\mathbb{N}}$ with $\varepsilon_n\downarrow 0$ such that, for every $n\in \mathbb N$, one has $\left\vert T_{n}-T\right\vert
	\leq\varepsilon_{n}S.$ Consider a $p$-bounded net
	$\left(  x_{\alpha}\right)  _{\alpha\in A}$ in $X$. Then there is $u\in E$ such that, for every $\alpha\in A$, one has $p(x_\alpha)\leq u$. We have to show that the net $\left(  Tx_{\alpha}\right)  _{\alpha\in A}$ has a $q$-convergent subnet.
	
	Let $n\in\mathbb{N}$. We say that a subnet $(w_\beta)_{\beta\in B}$ of $(x_\alpha)_{\alpha\in A}$ has property $P_n$
	if the net $\left(T_nw_\beta\right)_\beta$ is $q$-convergent in $Y$. 
	We intend to apply Theorem \ref{the:Azouzi}, where (i) is straightforward. To obtain (ii), as $T_n$ is compact,  it follows that, for every subnet $(w_\beta)_{\beta\in B}$ of $(x_\alpha)_{\alpha\in A}$, there is a subnet $(z_\gamma)_{\gamma\in  C}$ of $\left(  w_{\beta}\right)  _{\beta\in B}$ and $y_n\in Y$ such that $q(T_nz_\gamma-y_n)\to 0$ with respect to $\gamma$.
	The statement in Theorem \ref{the:Azouzi} now yields that there exists a subnet $(w_\beta)_{\beta\in B}$ of $(x_\alpha)_{\alpha\in A}$ that has property $P_n$ for every $n\in\mathbb{N}$. This means that there exists a sequence $(y_n)_{n\in\mathbb{N}}$ such that  $q(T_nw_\beta-y_n)\to 0$ with respect to $\beta$. 
	
	Let $n\in \mathbb{N}$. As $F$ is Dedekind complete, by Remark \ref{rem:p-conv}(ii), there exists a net 	
	$(f_{n,\beta})_{\beta\in B}$ in $F_+$ with $f_{n,\beta}\downarrow 0$ (with respect to $\beta$) and there is $\beta_n\in B$ such that, for every $\beta\in B $ with $\beta\geq \beta_n$, we have $q(T_nw_\beta-y_n)\leq f_{n,\beta}$. By \eqref{equ:o-conv}, we can take 
	\[f_{n,\beta}:=\sup\left\{q(T_nw_\gamma-y_n);\, \gamma\geq \beta\right\}.\]
	Next, we show that $(y_n)_{n\in\mathbb{N}}$ is a $q$-Cauchy sequence. Indeed, for every $n,m\in \mathbb{N}$ and for every $\beta\in B$ with $\beta\geq \beta_n$ and $\beta\geq \beta_m$, one has
	\begin{align*}
		q\left( y_{n}-y_{m}\right ) \ &= 	 q\left( y_{n}-T_nw_{\beta}+T_nw_{\beta} - Tw_{\beta} + Tw_{\beta} - T_mw_{\beta} +T_m w_{\beta}   -y_{m}\right )	\\ &
		\leq q\left( y_{n}-T_nw_{\beta}\right)+q\left(T_nw_{\beta} - Tw_{\beta}\right) + q\left( Tw_{\beta} - T_mw_{\beta}\right) + q\left(T_m w_{\beta}   -y_{m}\right )
		\\&
	\leq f_{n,\beta}+\left|T_n-T\right|p(w_\beta)+ \left|T-T_m\right|p(w_\beta)+ f_{m,\beta}
	\\&\leq f_{n,\beta}+ (\varepsilon_n+\varepsilon_m)Su+ f_{m,\beta}.
	\end{align*}
	Taking infimum over $\beta$ yields 
	\[q(y_n-y_m)\leq (\varepsilon_n+\varepsilon_m)Su,\]
	which shows that the sequence $(y_n)_{n\in\mathbb{N}}$ is $q$-Cauchy. As $Y$ is sequentially $q$-complete, there exists $y\in Y$ such that $q(y_n-y)\to 0$ as $n\to\infty$. It remains to show that the subnet $\left(Tw_\beta\right)_{\beta\in B}$ of $\left(Tx_\alpha\right)_{\alpha\in A}$ $q$-converges to $y$. To that end, define
	\[z_\beta:=\sup\left\{q(Tw_\gamma-y);\, \gamma\in B,\, \gamma\geq \beta\right\}\] 
and note that $z_\beta\downarrow$. We show  $z_\beta\downarrow 0$. For $n\in\mathbb{N}$ and $\beta,\gamma\in B$ with $\beta_n\leq \beta\leq \gamma$, we have
 \begin{align*}
 	q\left( Tw_\gamma-y\right ) \ &\leq q(Tw_\gamma-T_n w_\gamma)+q(T_nw_\gamma-y_n)+q(y_n-y)\\
 	&\leq \varepsilon_n Su+f_{n,\beta}+q(y_n-y). 	
	\end{align*}
	By taking supremum over $\gamma$, we get
	\[z_\beta\leq \varepsilon_n Su+f_{n,\beta}+q(y_n-y). 	\]
	As $F$ is Dedekind complete, taking infimum over $\beta$ yields that 
	\[\inf\{z_\beta;\, \beta\in B\}\leq \inf\{z_\beta;\, \beta \in B,\, \beta\geq \beta_n\} \leq\varepsilon_nSu+q(y_n-y).\]
	By taking infimum over $n$, we obtain $\inf\{z_\beta;\, \beta\in B\}\leq 0$, from which we infer that $z_\beta\downarrow 0$.
	Hence, the subnet $\left(Tw_\beta\right)_{\beta\in B}$ of $\left(Tx_\alpha\right)_{\alpha\in A}$ $q$-converges.	
\end{proof}
In the setting of pre-Riesz spaces, the condition on $(X,p,E)$ to be $p$-decomposable implies that $X$ is a vector lattice, see Proposition \ref{pro:pdecpcomplete}(i). In the subsequent statement we give conditions on an Archimedean pre-Riesz space $Y$ such that the assumptions of Theorem \ref{the:main} are satisfied.
\begin{corollary}\label{cor:final}
	Let $X$ be an Archimedean vector lattice with vector lattice cover $(X,i)$ where $i$ is the identity.
	Consider the lattice-normed space $(X,p,X)$ with $p\colon x\mapsto |x|$. Let $Y$ be 	
	an Archimedean pre-Riesz space with vector lattice cover $(F,j)$  such that $F$ is Dedekind complete and take the lattice-normed space $(Y,q,F)$ with $q\colon y\mapsto|j(y)|$. Let $Y$ be sequentially $q$-complete. Then
	\begin{itemize}
		\item[(i)] $M(X,Y)=\mathrm{L}^{\mathrm{b}}(X,Y)$, and
		\item[(ii)] for every sequence $\left(  T_{n}\right)_{n\in \mathbb{N}}$  of order compact operators in $\mathrm{L}^{\mathrm{b}}(X,Y)$ and $T\in \mathrm{L}^{\mathrm{b}}(X,Y)$ with $j\circ(T_n-T)\to 0$ relatively uniformly in $\mathrm{L}^{\mathrm{r}}(X,F)$, one has that $T$ is compact.
	\end{itemize}	  
\end{corollary}

\begin{proof}
	By Proposition \ref{pro:pdecpcomplete}(iii), $X$ is $p$-decomposable. Moreover, 
	$\mathrm{L}^\mathrm{b}(X,F)=\mathrm{L}^\mathrm{r}(X,F)$ is a vector lattice. Let $S\colon X\to Y$ be an order bounded operator. Then $j\circ S\colon X\to F$ is order bounded, hence $j\circ S\in \mathrm{L}^\mathrm{r}(X,F)$. The operator $|j\circ S|$ is a dominant of $S$. We show that $|j\circ S|$ is the exact dominant of $S$. Indeed,
	let $R\in \mathrm{L}(X,F)_+$ be a dominant of $S$, i.e., 
	for every 
	$x\in X$, we have $q(Sx)\leq Rp(x)$. Consequently, $|(j\circ S)(x)|\leq R|x|$. This implies $|j\circ S|\leq R$.
	We conclude $M(X,Y)=\mathrm{L}^{\mathrm{b}}(X,Y)$. Thus, $(\mathrm{L}^ \mathrm{b}(X,Y),\pi,\mathrm{L}^\mathrm{r}(X,F))$ with $\pi\colon S\mapsto |j\circ S|$ is a lattice-normed space. By Theorem \ref{the:ocomp_obounded}, for every $n\in\mathbb{N}$, the operator $T_n$ is order bounded, hence $T_n\in M(X,Y)$. Every $T_n$ is compact by Proposition \ref{pro:dolphin}(iii).
	Since $|j\circ(T_n-T)|\to 0$ relatively uniformly in $\mathrm{L}^{\mathrm{r}}(X,F)$, we have $T_n\xrightarrow{\mathrm{ru}-\pi}T$.
Theorem \ref{the:main} implies that $T$ is compact. 
\end{proof}

In the setting of Corollary \ref{cor:final}, it remains to be determined under which condition we get order compactness for $T$. 
By Remark \ref{rem:findimcompact} and Proposition \ref{pro:dolphin}(iii), if $Y$ is finite-dimensional or pervasive, then 
$T$ is compact if and only if $T$ is order compact. Recall that $Y$ is a finite-dimensional Archimedean pre-Riesz space if and only if $Y=Y_+-Y_+$ and, with respect to some norm, $Y_+$ is closed.

\begin{example} We discuss conditions on Archimedean pre-Riesz spaces $Y$ such that the assumptions in Corollary \ref{cor:final} are satisfied.	
	The space $Y$ is sequentially $q$-complete if, for instance,  $Y$ is finite-dimensional  or a $\sigma$-Dedekind complete vector lattice, see  Proposition \ref{pro:pdecpcomplete}(ii) and (v). Clearly, every vector lattice is pervasive. Therefore, in both cases, we get that $T$ is order compact.
	 
		More examples can be made by combining such building blocks with the aid of Lemma \ref{lem:lala}. Indeed, if $Y_1,\ldots,Y_m$ are finite-dimensional Archimedean pre-Riesz spaces or $\sigma$-Dedekind complete vector lattices, then $Y:=Y_1\times\cdots\times Y_m$ satisfies the conditions of Corollary \ref{cor:final}.
\end{example}

\end{document}